\documentclass[11pt,letterpaper]{article}
\usepackage[T1]{fontenc}
\usepackage{lmodern}
\usepackage[margin=1in]{geometry}
\usepackage{amsmath,amssymb,amsthm,mathtools}
\usepackage[protrusion=true,expansion=false]{microtype}
\usepackage{booktabs}
\usepackage{fancyhdr}
\usepackage[hidelinks,bookmarksnumbered=true]{hyperref}
\hypersetup{
  pdftitle={Odd Ising Periods and Their Algebraic Relations},
  pdfauthor={Brian Diaz},
  pdfsubject={Bessel moments, relative cohomology and conditional algebraic independence},
  pdfkeywords={Ising integrals, Bessel moments, mixed Hodge structures, periods, algebraic independence}
}

\allowdisplaybreaks[2]
\newtheorem{theorem}{Theorem}[section]
\newtheorem{proposition}[theorem]{Proposition}
\newtheorem{lemma}[theorem]{Lemma}
\newtheorem{corollary}[theorem]{Corollary}
\theoremstyle{definition}

\newtheorem{example}[theorem]{Example}
\theoremstyle{remark}
\newtheorem{remark}[theorem]{Remark}
\numberwithin{equation}{section}

\newcommand{\Q}{\mathbb Q}
\newcommand{\Z}{\mathbb Z}
\newcommand{\C}{\mathbb C}
\newcommand{\R}{\mathbb R}
\newcommand{\F}{\mathbb F}

\newcommand{\PP}{\mathbb P}
\newcommand{\G}{\mathbb G}
\newcommand{\aq}{\overline{\Q}}
\newcommand{\Kp}{\mathcal P_{\mathrm{proj}}}
\newcommand{\cU}{\mathcal U}
\newcommand{\cJ}{\mathcal J}
\newcommand{\cI}{\mathcal I}
\newcommand{\cL}{\mathcal L}
\newcommand{\cO}{\mathcal O}
\newcommand{\sg}{\mathrm{sgn}}
\newcommand{\dr}{\mathrm{dR}}
\newcommand{\et}{\mathrm{\acute et}}
\newcommand{\dd}{\mathrm d}
\newcommand{\dl}{\dd\log}

\newcommand{\mT}{\operatorname{MT}}
\newcommand{\td}{\operatorname{trdeg}}

\newcommand{\Hom}{\operatorname{Hom}}
\newcommand{\GL}{\operatorname{GL}}

\newcommand{\Sym}{\operatorname{Sym}}

\newcommand{\Bl}{\operatorname{Bl}}
\newcommand{\diag}{\operatorname{diag}}

\newcommand{\Rea}{\operatorname{Re}}
\newcommand{\orb}{\textup{(O)}}
\newcommand{\mtwo}{\textup{(M)}}
\newcommand{\linkarxiv}[1]{\href{https://arxiv.org/abs/#1}{arXiv:#1}}
\newcommand{\one}{\mathbf{1}}

\title{Odd Ising Periods and Their Algebraic Relations}
\author{Brian Diaz}
\date{}

\begin{document}
\maketitle

\begin{abstract}
Let $C_{N,k}$ denote the Ising-class integrals of Bailey, Borwein and Crandall. In this paper we study the algebraic relations among the $C_{N,k}$ for $N$ and $k$ odd. For $N=2n+1\geq 3$, we show that any $n+1$ distinct odd moments satisfy an inhomogeneous linear relation over $\Q$ whose coefficients alternate in sign. We obtain these relations by realizing the moments in a relative cohomology group and computing the coordinates of its weight-zero class. We also determine the unipotent radical of the Mumford--Tate group for any finite collection of these extensions.

Assuming the period-orbit and dyadic comparison statements of OpenAI in the cases specified in Section~\ref{sec:arith}, we show that these linear relations generate the ideal of all polynomial relations over the field of smooth projective periods. In particular, under the same hypotheses, we obtain
\[
 \td_{\aq}\aq(C_3,C_5,\ldots,C_{2n+1})=n,
 \qquad C_N=C_{N,1}.
\]
\end{abstract}

\section{Introduction}\label{sec:intro}

For integers $N\geq 1$ and $k\geq 0$, Bailey, Borwein and Crandall \cite[(36)--(37)]{BBC} considered the Ising-class integrals
\begin{equation}\label{eq:C}
 C_{N,k}=\frac{1}{N!}\int_{\R^N}
 \frac{\dd u_1\cdots\dd u_N}{(\cosh u_1+\cdots+\cosh u_N)^{k+1}}.
\end{equation}
Let $I_0$ and $K_0$ denote the modified Bessel functions of the first and second kind, respectively, of order zero. Using the Laplace integral for the denominator in \eqref{eq:C}, one obtains
\[
 C_{N,k}=\frac{2^N}{N!\,k!}\int_0^\infty t^kK_0(t)^N\,\dd t.
\]
Throughout this paper we write $C_N=C_{N,1}$ and $c_{N,j}=C_{N,2j-1}$ for $j\geq 1$.

Consider, for instance, the identities
\begin{align*}
 6C_{3,1}-27C_{3,3}&=4,\\
 10C_{5,1}-855C_{5,3}+3375C_{5,5}&=4.
\end{align*}
The first expresses $C_{3,3}$ in terms of $1$ and $C_3$. Similarly, the second expresses $C_{5,5}$ in terms of $1$, $C_5$ and $C_{5,3}$. It is natural to ask whether $C_3$, $C_5$ and $C_{5,3}$ themselves satisfy a polynomial relation over $\aq$. More generally, for a given collection of odd moments, how many of these moments are algebraically independent, and to what extent do the inhomogeneous linear relations account for all the algebraic relations among them?

Borwein and Salvy \cite{BS} obtained recurrences for the moments of powers of $K_0$. Zhou \cite[Theorems 1.2 and 2.1]{Zlin} gave dimension bounds and sum rules for Bessel moments, including an inhomogeneous sum rule for the integrals involving only $K_0$. Determinant and quadratic relations for Bessel moments were studied by Zhou \cite{Zdet,Zquad} and by Fres\'an, Sabbah and Yu \cite{FSYquad}. For the de Rham interpretation of the dimension bounds, see \cite[Remark 6.8]{FSYquad}.

\subsection{Main results}

Let $\Kp$ denote the field generated over $\aq\subset\C$ by the periods of all smooth projective varieties over $\aq$. More precisely, we adjoin the entries of the de Rham to Betti comparison matrices in all degrees, computed with respect to algebraic de Rham bases and rational Betti bases. Taking $\PP^1$ gives $2\pi i\in\Kp$. Since $C_1=2$, we restrict our attention to odd $N\geq 3$.

For the numerical algebraic independence results we assume the period-orbit assertion \orb\ of \cite[Theorem 7.3]{OAIorbit} and the dyadic comparison assertion \mtwo\ of \cite[Theorem 15.3]{OAImt}. In Section~\ref{sec:arith} we state the precise cases over a point that we use and verify the conditions on our cohomological realizations.

\begin{theorem}\label{th:main}
Assume \orb\ and \mtwo. For every finite set $\cI$ of distinct odd integers at least three,
\[
 \td_{\Kp}\Kp(C_N\mid N\in\cI)=|\cI|.
\]
In particular $C_3,C_5,C_7,\ldots$ are algebraically independent over $\aq$.
\end{theorem}

We now consider odd moments with arbitrary second indices. As a special case, taking $\cJ_N=\{1\}$ for each $N$ recovers Theorem~\ref{th:main}.

\begin{theorem}\label{th:all}
Let $\cI$ be as in Theorem~\ref{th:main} and let $\cJ_N\subset\Z_{>0}$ be finite for each $N\in\cI$. Assuming \orb\ and \mtwo, we have
\begin{equation}\label{eq:td}
 \td_{\Kp}\Kp(c_{N,j}\mid N\in\cI,\ j\in\cJ_N)
  =\sum_{N\in\cI}\min\{|\cJ_N|,(N-1)/2\}.
\end{equation}
The ideal of polynomial relations over $\Kp$ is generated by affine linear forms over $\Q$, each supported on a single $N$. More precisely, if $N=2n+1$ and $j_0<\cdots<j_n$, there are positive rational numbers $a_0,\ldots,a_n$ such that
\begin{equation}\label{eq:alt}
  \sum_{s=0}^{n}(-1)^s a_s c_{N,j_s}=1.
\end{equation}
The identity \eqref{eq:alt} holds independently of \orb\ and \mtwo. Under \orb\ and \mtwo, a generating set for the ideal is obtained as follows. For each $N=2n+1$ with $|\cJ_N|>n$, fix any $n$ indices in $\cJ_N$ and apply \eqref{eq:alt} to these indices together with each of the remaining indices in turn.
\end{theorem}

For instance, take $\cJ_3=\{1,2\}$ and $\cJ_5=\{1,2,3\}$. It follows from Theorem~\ref{th:all}, under \orb\ and \mtwo, that
\[
 \td_{\Kp}\Kp(C_{3,1},C_{3,3},C_{5,1},C_{5,3},C_{5,5})=3.
\]
In this case the two identities at the beginning of the paper generate the entire ideal of relations. In particular, $C_3$, $C_5$ and $C_{5,3}$ are algebraically independent over $\Kp$ under the same hypotheses.

\subsection{The relative cohomology of the odd Ising integrals}

In order to obtain \eqref{eq:alt}, it is important to account for the constant term. For $N=2n+1$, we construct an exact sequence of rational mixed Hodge structures
\begin{equation}\label{eq:sesintro}
 0\longrightarrow \Q(0)e_N\longrightarrow V_N
 \xrightarrow{\rho_N} W_N\longrightarrow0.
\end{equation}
We obtain \eqref{eq:sesintro} by taking the sign component of the relative cohomology of a toric pair. The integration chain corresponding to the positive reals takes the value $1$ on $e_N$. Thus expressing $e_N$ in terms of the classes of any $n+1$ odd moments gives an inhomogeneous relation among the moments.

The quotient $W_N$ is pure of weight $N+1$ and has a one-dimensional component of type $(N+1-2j,2j)$ for each $1\leq j\leq n$. Here we use the convention that $\Q(-1)$ has weight two. In Appendix~\ref{app:kl} we identify $W_N$ with the middle Kloosterman cohomology studied by Fres\'an, Sabbah and Yu \cite{FSY}.

Our next result is independent of the arithmetic hypotheses.

\begin{theorem}\label{th:hodge}
Let $V=\bigoplus_{N\in\cI}V_N$ and let $E$ be any finite direct sum of polarizable pure rational Hodge structures. The unipotent radical of $\mT(V\oplus E)$ is
\[
 \cU=\bigoplus_{N\in\cI}\Hom_\Q(W_N,\Q e_N),
\]
acting by $1+b_N\rho_N$ on $V_N$ and trivially on $E$. For each $N=2n+1$, any $n$ distinct moment classes project to a basis of the complexified quotient.
\end{theorem}

A key observation is that the projection $P_N$ onto $\C e_N$ along $F^2V_{N,\C}$ gives a way of testing the extension on each of the individual moment classes. Indeed, if $v_j$ denotes the Betti realization of the differential form associated to $c_{N,j}$, we show that
\[
 (\overline{P_N}-P_N)v_j=\beta_{N,j}e_N,\qquad \beta_{N,j}>0
 \quad (j\geq 1).
\]
The positivity follows from a cofactor expansion of a matrix of Bessel moments. Since the weights $N+1$ are distinct as $N$ varies, a Vandermonde determinant allows us to separate the action on the $C_N$. For several moments at a fixed $N$, we use the Hodge decomposition of $W_N$ to separate the remaining directions.

We construct the relative cohomology group and determine its weights and rank in Sections~\ref{sec:geometry} and~\ref{sec:rank}. In Sections~\ref{sec:poles}--\ref{sec:radical} we compute the Hodge filtration and the period matrix and prove Theorem~\ref{th:hodge}. In Section~\ref{sec:arith} we apply \orb\ and \mtwo\ to prove Theorem~\ref{th:main}. Finally, in Section~\ref{sec:relations} we prove Theorem~\ref{th:all} and give a recurrence for computing the coefficients in \eqref{eq:alt}.

\section{A relative cohomology group for the Ising integrals}\label{sec:geometry}
Let $N=2n+1\geq 3$ and put $d=N-1$. We first express $c_{N,j}$ as the integral of a rational differential form in $d$ variables. We then compactify the region of integration in order to regard this integral as a relative period.

All varieties and differential forms in this construction are defined over $\Q$. Unless otherwise specified, cohomology will mean rational Betti cohomology with its mixed Hodge structure. We use functoriality and strictness in this category \cite{DelII,DelIII,PS}. We denote the comparison from de Rham to Betti cohomology by $\Pi$, so that $\sigma\Pi[\omega]=\int_\sigma\omega$.

\subsection{Quotient by simultaneous scaling}
Let $T=\G_m^N/\G_m$, where $\G_m$ is embedded diagonally. Taking $x_N=1$, we write
\[
 A=\sum_{i=1}^N x_i,\qquad A'=\sum_{i=1}^N x_i^{-1},\qquad
 \Phi=AA',\qquad \Omega=\bigwedge_{i=1}^{d}\dl x_i.
\]
The product $\Phi$ is invariant under simultaneous scaling of the $x_i$. Since the determinant of the action of $S_N$ on the character lattice is the sign character, $\pi^*\Omega=\sg(\pi)\Omega$. For $j\geq 1$, let
\begin{equation}\label{eq:moment}
 \omega_j=\Phi^{-j}\Omega,\qquad
 J_{N,j}=\int_{\R_{>0}^{\,d}}\omega_j,\qquad
 \kappa_{N,j}=\frac{2^{2j-1}\Gamma(j)^2}{N!\,\Gamma(2j)} .
\end{equation}
Making the change of variables $e^{u_i}=s x_i$ in \eqref{eq:C}, we have $s=e^{u_N}$ and the absolute value of the Jacobian in logarithmic coordinates is one. By the beta integral,
\[
 \int_0^\infty(sA+A'/s)^{-2j}\frac{\dd s}{s}
 =\frac{\Gamma(j)^2}{2\Gamma(2j)}(AA')^{-j},
\]
where we have made the substitution $v=s^2 A/A'$. Consequently,
\begin{equation}\label{eq:scale}
 c_{N,j}=\kappa_{N,j}J_{N,j},\qquad C_N=2J_{N,1}/N! .
\end{equation}

\subsection{A compactification}
Let $X$ be the smooth projective toric variety of the braid fan in $\R^N/\R(1,\ldots,1)$, and $B=X\setminus T$. The fan is the normal fan of the permutohedron. The consecutive ratios for each total ordering are a basis of characters. Boundary components are indexed by nonempty proper subsets of $\{1,\ldots,N\}$, and collections of components meet precisely for chains of subsets. Equivalently the open orbits are indexed by ordered set partitions \cite[\S2.4.1]{DST}.

Denote the closures of $A=0$ and $A'=0$ by $D_+$ and $D_-$, respectively. Write
\[
 D=D_++D_-,\quad U=X\setminus D,\quad B_U=B\cap U,\quad
 Z=D_+\cap D_-,\quad Z^\circ=Z\cap T.
\]

\begin{lemma}\label{lem:snc}
The divisor $B+D$ has simple normal crossings. The intersection $Z$ is smooth projective of dimension $d-2$. The divisor of $\omega_1$ on $X$ is $-D$.
\end{lemma}
\begin{proof}
In the chart for an ordering $i_1,\ldots,i_N$ let $y_a=x_{i_a}/x_{i_{a+1}}$. Then
\[
 f=x_{i_1}A'=\sum_{k=0}^d y_1\cdots y_k,\qquad
 g=A/x_{i_N}=\sum_{k=0}^d y_d\cdots y_{d-k+1},
\]
with empty products equal to one. Neither polynomial is divisible by a coordinate, so $f=0$ defines $D_-$ and $g=0$ defines $D_+$. On a boundary stratum $f$ uses the coordinates before the first zero, and $g$ the coordinates after the last zero. At their respective zeros the derivatives with respect to $y_1$ and $y_d$ are $-1/y_1$ and $-1/y_d$. A missing end block of variables makes the corresponding equation $1=0$. Thus the equations cut every boundary stratum transversally.

In the open torus each hypersurface is smooth. At a common zero, dependence of the differentials would imply dependence of $(1,\ldots,1)$ and $(x_i^{-2})_i$ after lifting to $\G_m^N$. Then $x_i=\pm a$ for a fixed $a\ne0$, incompatible with $A=0$ because $N$ is odd. A tuple of all $N$th roots of unity gives a point of $Z^\circ$, so the intersection has the asserted dimension. Finally $\Phi=fg/(y_1\cdots y_d)$ gives
\begin{equation}\label{eq:chart}
 \omega_j=\pm\frac{(y_1\cdots y_d)^{j-1}}{(fg)^j}
 \,\dd y_1\wedge\cdots\wedge\dd y_d .
\end{equation}
For $j=1$ this proves the divisor assertion.
\end{proof}

On the positive sector $x_{i_1}\le\cdots\le x_{i_N}$ the ratios range over $(0,1]$. Its closure in the chart is a cube on which $f,g\ge1$. The sum of the $N!$ oriented cubes has cancellation on the tie faces and all remaining faces lie in $B_U$. We obtain
\[
 \sigma_N\in H_d(U,B_U\,;\Q),\qquad
 \sigma_N\Pi[\omega_j]=J_{N,j}>0 .
\]
Equation \eqref{eq:chart} also proves absolute convergence. The chain and forms both transform by sign. We consider the rational summand
\begin{equation}\label{eq:V}
 V_N=H^d(U,B_U\,;\Q)^\sg,\qquad
 e_{\sg}=\frac{1}{N!}\sum_{\pi\in S_N}\sg(\pi)\pi^* ,
\end{equation}
where the superscript denotes the image of $e_\sg$. The forms are regular top forms on $U$ and restrict to zero on all boundary strata, so they define relative de Rham classes. By Lemma~\ref{lem:snc}, $K_X(D)$ is trivialized by $\omega_1$. Relative logarithmic comparison \cite[Corollary 4.15]{BD} gives
\[
 F^d V_{N,\dr}=\Q[\omega_1].
\]
The higher moment classes require more information about the filtration.

\section{The weights and rank of the sign component}\label{sec:rank}

We now determine the two terms in \eqref{eq:sesintro}. The weight-zero term comes from the torus $T$, whereas the other term is obtained by taking successive residues along $D_+$ and $D_-$. We first examine the contribution of the boundary strata.

\subsection{The sign component on the boundary}
For a block of $b\ge1$ coordinates set $T_b=\G_m^b/\G_m$. We use compact supports on the open strata.

\begin{lemma}\label{lem:block}
The only nonzero sign part of $H_c^*(T_b)$ is $\Q(0)$ in degree $b-1$. The hyperplane $\sum x_i=0$ in $T_b$ has no sign component in either ordinary or compactly supported cohomology. The same holds for $\sum x_i^{-1}=0$.
\end{lemma}
\begin{proof}
Let $L_b$ denote the standard representation. Then $H^k(T_b)=(\bigwedge^k L_b)(-k)$. For $k<b-1$ even $\bigwedge^k\Q^b$ has no sign, since it is induced from the sign of $S_k$ times the trivial representation of $S_{b-k}$. In top degree $\det L_b$ is sign. Duality gives the first assertion.

For $b=1$ the hyperplane is empty. Otherwise it is $\PP^{b-2}$ with its coordinate sections removed. Use the closed-cover resolution of the coordinate boundary to compute relative cohomology in this projective space. An intersection with $k$ coordinates set to zero is nonempty only if $b-k\ge2$. It is a projective space with trivial action on cohomology. Ordering the $k$ sections contributes the sign of $S_k$ and leaves $S_{b-k}$ trivial. Induction to $S_b$ therefore excludes sign in every term, including $k=0$. Exactness of the rational projector excludes it in the abutment. Apply duality and then inversion.
\end{proof}

\begin{lemma}\label{lem:Z}
For $r=d-2$ the maps
\[
 H_c^i(Z^\circ)^\sg\longrightarrow H^i(Z)^\sg
 \longrightarrow H^i(Z^\circ)^\sg
\]
are isomorphisms. All three spaces vanish unless $i=r$.
\end{lemma}
\begin{proof}
An orbit in the proper boundary corresponds to an ordered partition $(I_1,\ldots,I_s)$ with $s\ge2$. Its torus is $\prod_a T_{|I_a|}$. In the coordinates of Lemma~\ref{lem:snc} the block cuts are precisely the zero ratios. On the orbit the equations of $Z$ impose the reciprocal hyperplane on the first block and the ordinary hyperplane on the last. If an end block has size one the intersection is empty.

The stabilizer is $\prod_a S_{I_a}$, and the restriction of sign is the product of the block signs. The K\"unneth formula, Lemma~\ref{lem:block} and induction exclude sign on the compactly supported cohomology of each union of conjugate strata. Filtering by dimension gives $H_c^*(Z\cap B)^\sg=0$. This proves the first isomorphism. Its dual is the second, since $Z$ and $Z^\circ$ are smooth and sign is self-dual. Finally $Z^\circ$ is closed in the affine torus and is smooth of complex dimension $r$. The affine CW dimension bound and duality give vanishing of ordinary cohomology above $r$ and of compactly supported cohomology below $r$. This also applies to $r=0$.
\end{proof}

\subsection{Two residues}
For a locally closed subvariety $L$ occurring below put $H^i(L\mid B)=H^i(L,L\cap B)$. If $L$ is proper this equals $H_c^i(L\setminus B)$. For a smooth divisor $F$ transverse to the boundary strata, relative purity gives the exact terms
\begin{equation}\label{eq:gysin}
 H^{i-2}(F\mid B)(-1)\to H^i(L\mid B)\to H^i(L\setminus F\mid B)
 \to H^{i-1}(F\mid B)(-1).
\end{equation}
Indeed the relative complex is the total complex of restrictions to the intersections of components of $B$, augmented by $L$. The localization triangles on these intersections are compatible, since the normal line of $F$ pulls back to the normal line on each transverse intersection. Purity and totalization give \eqref{eq:gysin} in mixed Hodge structures.

\begin{proposition}\label{prop:weights}
The sign part of $H^i(U,B_U)$ vanishes for $i\ne d$. There is an exact sequence
\begin{equation}\label{eq:ses}
 0\longrightarrow H_c^d(T)^\sg\longrightarrow V_N
   \xrightarrow{\rho_N} W_N:=H^{d-2}(Z)^\sg(-2)\longrightarrow0 .
\end{equation}
Its two terms on the ends are pure of weights $0$ and $w_N=N+1$.
\end{proposition}
\begin{proof}
Both $H^*(D_\pm\mid B)^\sg$ vanish by Lemma~\ref{lem:block}. Removing $D_+$ from $X$ leaves only $H_c^d(T)^\sg$ in the sign part. Removing $Z$ from $D_-$ gives
\[
 H^i(D_-\setminus Z\mid B)^\sg
   \simeq H^{i-1}(Z\mid B)^\sg(-1)
   \simeq H^{i-1}(Z)^\sg(-1).
\]
By Lemma~\ref{lem:Z} this is concentrated in degree $d-1$. Apply \eqref{eq:gysin} to $D_-\setminus Z$ in $X\setminus D_+$. This gives \eqref{eq:ses} with its two residue twists. The weight of the quotient is $(d-2)+4=d+2$ by smooth projectivity.
\end{proof}

The unit in \eqref{eq:ses} has a canonical normalization once the orientation is fixed. In the coordinates $x_N=1$ use the product of the generators of $H_c^1(\G_m)=H^1(\PP^1,\{0,\infty\})$ evaluating to one on the positive interval. Each generator comes from a difference of endpoint values under the connecting map on $H^0$. Thus in these compatible rational Betti and de Rham bases the comparison on the line is $1$. Write $e_N$ for the resulting generator in either realization. We have $\sigma_N(e_N)=1$.

\subsection{A rank calculation by fixed sets}
\begin{proposition}\label{prop:rank}
We have $\dim V_N=n+1$ and $\dim W_N=n$.
\end{proposition}
\begin{proof}
For an $S_N$-variety $Y$ put $\chi_{\sg}(Y)=\sum_i(-1)^i\dim H_c^i(Y)^\sg$. On $Y^*=T\setminus D$ inclusion-exclusion and Lemmas~\ref{lem:block} and~\ref{lem:Z} give
\[
 \chi_{\sg}(Y^*)=1+\dim H^r(Z)^\sg=\dim V_N,
\]
since $d,r$ are even. This is an equality of Euler characteristics. We do not identify the cohomology groups of $Y^*$ with those of the relative pair.

For a permutation $\pi$ the alternating compactly supported trace is $\chi_c((Y^*)^\pi)$. To see this, stratify by the stabilizer under the cyclic group generated by $\pi$. On each stratum the residual cyclic group acts freely, so the quotient map is a finite covering. Subdivide the base into finitely many semialgebraic cells over which the cover is trivial. On the lifted cells the trace is zero if the residual group is nontrivial, as the generator permutes the sheets freely. Only the fixed stratum remains.

Suppose the cycle lengths are $a_1,\ldots,a_k$. On $Y^*$ we may normalize by $A=1$, so a fixed projective tuple is constant on each cycle. Thus the fixed locus is the projective torus in $k$ variables with both $\sum a_i z_i$ and $\sum a_i/z_i$ nonzero. Consider the auxiliary hypersurface
\[
 K_\pi=\left\{z\in(\C^\times)^k:\ \sum_i a_i(z_i+z_i^{-1})=0\right\}.
\]
On a scaling orbit the equation has two solutions when both sums are nonzero, every scalar is a solution when both vanish, and otherwise there is none. The second fiber has Euler characteristic zero. Integrating the fiber Euler characteristics gives
$\chi_c(K_\pi)=2\chi_c((Y^*)^\pi)$.

Map $K_\pi$ to $\sum t_i=0$ by $t_i=a_i(z_i+z_i^{-1})$. The fiber has size $\prod_i(2-\one_{t_i\in\{\pm2a_i\}})$. In the expansion, prescribing $s<k$ exceptional coordinates gives $2^s$ affine spaces, each of Euler characteristic one. Prescribing all $k$ is impossible because $\sum a_i=N$ is odd. Consequently
\[
 \chi_c(K_\pi)=\sum_{s=0}^{k-1}(-1)^s\binom{k}{s}2^{k-s}2^s
   =(-1)^{k-1}2^k.
\]
The signed trace on $Y^*$ is therefore $2^{k-1}$. This counts the even subsets of $\{1,\ldots,N\}$ fixed by $\pi$, since a fixed subset is a union of cycles and at least one cycle has odd length. The average over $S_N$ counts the orbits of even subsets. Their sizes are $0,2,\ldots,2n$, yielding $n+1$ orbits. Now use \eqref{eq:ses}.
\end{proof}

\section{The filtration of the relative moment classes}\label{sec:poles}
We have seen that $[\omega_1]$ generates $F^dV_{N,\dr}$. In order to determine the Hodge filtration, we need an analogous estimate for $[\omega_j]$ when $2\leq j\leq n$. Since two lifts of a given class in $W_N$ can differ by a multiple of $e_N$, we carry out the calculation in relative cohomology.

\begin{proposition}\label{prop:poles}
For $1\le j\le n$ put $p_j=N+1-2j$. Then
\[
 [\omega_j]\ \in\ F^{p_j}V_{N,\dr}.
\]
\end{proposition}
\begin{proof}
Use the filtered relative logarithmic complex
\[
 \cL^\bullet=\Omega_X^\bullet(\log(D+B))(-B),
 \qquad F^p\cL^\bullet=\cL^{\ge p}.
\]
We recall why the relative condition has this form. Resolve the pair by restricting forms with log poles on $D$ to the intersections of components of $B$, including the initial term on $X$. This computes the filtered relative group by logarithmic comparison on the strata \cite{DelII,DelIII,BD}. In coordinates $b_1,\ldots,b_s$ for the branches of $B$, a wedge not containing $\dd b_i$ has to be divisible by $b_i$ to vanish on that face. The resulting kernel in each degree is precisely $\cL^\bullet$. For each basis wedge, exactness in the other positions is the usual alternating resolution of a union of coordinate hyperplanes. Thus the stated filtered complex computes the pair.

For an effective $E=a_+D_++a_-D_-$, regard $\cL^\bullet(E)$ as a complex of meromorphic forms with ordinary exterior derivative. For example, differentiating $z^{-a}$ contributes the logarithmic factor $-a\,\dl z$ times $z^{-a}$. Fix $i\in\{+,-\}$ with $a_i>0$ and consider the quotient complex
\begin{equation}\label{eq:quotient}
 Q_i^\bullet=\cL^\bullet(E)/\cL^\bullet(E-D_i).
\end{equation}
We claim it has a contracting homotopy that lowers form degree by one. In an adapted coordinate $z$ defining $D_i$ take
\[
 H=-a_i^{-1}\iota_{z\partial_z}.
\]
On the log cotangent restricted to $D_i$, contraction by this vector is simply the residue functional on log one-forms. It is independent of coordinates, since replacing $z$ by a unit times $z$ adds a regular form to $\dl z$. Extend the functional by exterior contraction and tensor by the restricted line factors in \eqref{eq:quotient}. This identifies the stated local operators on overlaps. In adapted coordinates the Lie derivative by $z\partial_z$ acts on the quotient by $-a_i$. Indeed the coefficient modulo $z$ has zero derivative, all log basis entries are fixed, and the factor $z^{-a_i}$ gives $-a_i$. The other pole and the boundary factors use transverse coordinates. Cartan's formula yields $\dd H+H\dd=1$ on the quotient.

For clarity, take an affine \v Cech cover with affine finite intersections. In \v Cech degree $c$ the total differential is $\delta+(-1)^c\dd$, so $(-1)^c H$ contracts the total quotient. Given a cocycle with minimum form degree $b$, apply this homotopy to its image in the quotient. The resulting primitive has minimum form degree at least $b-1$. It lifts term by term on affine intersections by exactness for quasi-coherent sheaves. Subtract the total differential of a lift. This removes one pole step and decreases the minimum form degree by at most one.

By \eqref{eq:chart}, $\omega_j$ starts as a degree $d$ cocycle in $\cL^\bullet((j-1)D)$. Remove $j-1$ steps along each divisor. We obtain a cocycle in $\cL^\bullet$ of form degree at least $d-2(j-1)=p_j$. Its restriction to the open pair represents the same class, since all subtracted terms are relative coboundaries there. The sign projector respects the filtration. This proves the claim.
\end{proof}

\begin{remark}
In Section~\ref{sec:radical} we will see that $N+1-2j$ is the largest $p$ for which $[\omega_j]\in F^pV_{N,\dr}$ when $1\leq j\leq n$. For Theorem~\ref{th:main}, it suffices that all $n$ classes belong to $F^2V_{N,\dr}$.
\end{remark}

\section{The period matrix and its minors}\label{sec:angular}

For a fixed $N=2n+1$, write $v_j=\Pi[\omega_j]\in V_{N,\C}$. Integrating over $\sigma_N$ gives the moments $J_{N,j}$ and hence one row of the period matrix. We obtain the other $n$ rows by allowing some of the coordinates to vary over circles.

\subsection{Construction of the cycles}

For $0\le m\le n$ keep $x_N=1$ and vary $x_{m+1},\ldots,x_d$ over the positive reals. Define
\begin{equation}\label{eq:angles}
 a=\sum_{i>m}x_i,\qquad b=\sum_{i>m}x_i^{-1},\qquad
 R=\sqrt{a/b},\qquad x_i=R e^{i\theta_i}\quad(1\le i\le m).
\end{equation}
The angles range independently over the oriented circle. Orient the locus by the angles first, followed by the remaining log-coordinates.

\begin{lemma}\label{lem:rows}
The closures of \eqref{eq:angles} define rational relative cycles $\tau_m$, with $\tau_0=\sigma_N$ and $\tau_m(e_N)=\delta_{m0}$.
\end{lemma}
\begin{proof}
Cauchy--Schwarz gives $\sqrt{ab}\ge N-m>m$. For $c=1-m/(N-m)>0$ we have
\[
 \Rea A\ge ca,\qquad \Rea A'\ge cb,\qquad
 \max_i|x_i|\le a,\qquad \max_i|x_i^{-1}|\le b.
\]
The maps to projective space given by the $x_i$ and by their reciprocals extend to $X$ by the monomials in Lemma~\ref{lem:snc}. The inequalities bound the normalized sums away from zero, so the compact closure avoids both divisors. The parametrized locus is a closed smooth submanifold of $T(\C)$, so its frontier in $X(\C)$ lies in $B_U$.

The closure is semialgebraic. Triangulate it compatibly with the interior and the boundary strata and reparametrize each simplex compatibly to obtain $C^1$ maps \cite[Theorems 2.2 and 3.1]{OS}. The oriented $d$-simplices cancel in pairs along interior faces. The frontier has smaller dimension and contributes nothing to the integral of a smooth $d$-form. This constructs a relative chain and justifies evaluation by the parametrization. We only need the restrictions of these rational Betti rows to $V_N$.

A compactly supported smooth top form on $\R^d$ of integral one pulls back by log-moduli to a compactly supported form on $T(\C)$, extended by zero near $B$. It represents $e_N$ because $H_c^d(T)$ is a line and its value on the positive chamber is one. On the $m$th locus log-moduli have rank at most $d-m$, giving the required zero for $m>0$.
\end{proof}

\subsection{Evaluation in terms of Bessel moments}
Write
\begin{equation}\label{eq:BM}
 B_{N,m,j}=\int_0^\infty t^{2j-1} I_0(t)^m K_0(t)^{N-m}\,\dd t,\qquad
 r_m=(2\pi i)^{-m}\tau_m .
\end{equation}
We use the normalized rows $r_m$ in computing determinants. The rational Betti functionals are the $\tau_m$, so that complex conjugation on the normalized rows introduces the factor $(-1)^m$.

\begin{proposition}\label{prop:bess}
For $0\le m\le n$ and $j\ge1$,
\begin{equation}\label{eq:matrix}
 M_{mj}:=r_m(v_j)
 =\frac{2^{N+1-m-2j}}{\Gamma(j)^2}B_{N,m,j}.
\end{equation}
\end{proposition}
\begin{proof}
On \eqref{eq:angles}, insert
\[
 (AA')^{-j}=\frac{1}{\Gamma(j)^2}
 \int_0^\infty\int_0^\infty (su)^{j-1}e^{-sA-uA'}\,\dd s\,\dd u .
\]
In the wedge $\Omega$ the terms $\dl R$ vanish against the free positive log-coordinates. After integration in $s,u$, the absolute integral is bounded by a constant times the integral of $(ab)^{-j}$ in the remaining positive log-coordinates. This is finite by the ordered-sector calculation \eqref{eq:chart} with $N-m$ variables, which on the positive chamber uses no parity assumption. We may therefore change the order of integration.

Each normalized angular integral contributes
\[
 \frac1{2\pi}\int_0^{2\pi}
 e^{-sR e^{i\theta}-uR^{-1}e^{-i\theta}}\dd\theta
   =\sum_{k\ge0}\frac{(su)^k}{(k!)^2}=I_0(2\sqrt{su}),
\]
by taking the constant term. Each free positive variable contributes $2K_0(2\sqrt{su})$ and the fixed coordinate contributes $e^{-s-u}$. With $s=tw/2$, $u=t/(2w)$ the absolute Jacobian is $t/(2w)$. The $w$-integration against $\dd w/w$ contributes $2K_0(t)$ \cite[\S10.32]{DLMF}. The remaining factors give \eqref{eq:matrix}.
\end{proof}

\begin{proposition}[Strict total positivity]\label{prop:tp}
Every square minor of $M=(M_{mj})_{0\le m\le n,\ j\ge1}$ taken in increasing row and column order is positive. In particular, any $n$ distinct columns project to a basis of $W_{N,\C}$, and any $n+1$ distinct columns form a basis of $V_{N,\C}$.
\end{proposition}
\begin{proof}
Remove the positive row and column factors in \eqref{eq:matrix}. The entries then have the form
\[
 \int_0^\infty R_0(t)^m(t^2)^{j-1}\,\dd\mu(t),\qquad
 R_0(t)=I_0(t)/K_0(t),\qquad \dd\mu(t)=tK_0(t)^N\,\dd t.
\]
Both $R_0(t)$ and $t^2$ are strictly increasing on $t>0$. In fact $R_0'=1/(tK_0^2)$ by the Wronskian \cite[\S10.28]{DLMF}. For increasing row indices $m_a$ and column indices $j_a$, the minor of size $k$ of the rescaled matrix equals
\[
 \int_{0<t_1<\cdots<t_k}
 \det[R_0(t_b)^{m_a}]_{a,b=1}^k\,
 \det[(t_b^2)^{j_a-1}]_{a,b=1}^k\prod_{b=1}^k\dd\mu(t_b).
\]
This is Andr\'eief's integration identity, obtained by expanding and relabeling the variables \cite{Forrester}. Absolute integrability holds termwise by Proposition~\ref{prop:bess}. Both generalized Vandermonde determinants are positive. Indeed each is an ordinary positive Vandermonde times a Schur polynomial with nonnegative coefficients, evaluated on strictly positive variables. The ordered domain has positive measure.

The rows with $1\le m\le n$ vanish on $e_N$, and their minors of size $n$ are nonzero. The last assertions now follow from Proposition~\ref{prop:rank}.
\end{proof}

\section{The action on the individual Ising periods}\label{sec:cofactor}

We first consider one odd moment for each $N$. Our aim is to find an element of the Mumford--Tate group whose action on the chosen period adds an arbitrary complex number and fixes the periods corresponding to the other indices. To do this we compare the projection onto the weight-zero subspace with its complex conjugate.

\subsection{A cofactor formula}
By Proposition~\ref{prop:poles}, $v_1,\ldots,v_n$ lie in $F^2V_{N,\C}$. The projection $\rho_N$ is injective there, since its kernel has type $(0,0)$. Proposition~\ref{prop:tp} gives
\begin{equation}\label{eq:S}
 \mathcal F_N=F^2V_{N,\C}=\langle v_1,\ldots,v_n\rangle
 \xrightarrow[\rho_N]{\sim} W_{N,\C}.
\end{equation}
Write $P_N$ for projection onto $\C e_N$ along $\mathcal F_N$. A bar will always mean scalar conjugation in a real Betti basis. Define
\[
 D_m=\det M_{\{0,\ldots,n\}\setminus\{m\},\{1,\ldots,n\}},
 \qquad 0\le m\le n .
\]
All $D_m$ are positive, with the indicated order on the rows.

\begin{lemma}[Displacement of a moment]\label{lem:displace}
Let $\Delta_N=\overline{P_N}-P_N$. It kills $e_N$ and for every $j\ge1$ satisfies
\begin{equation}\label{eq:displ}
 \Delta_N(v_j)=\beta_{N,j}e_N,\qquad
 \beta_{N,j}=\frac{2}{D_0}
 \sum_{\substack{1\le m\le n\\m\ {\rm odd}}}D_m M_{mj}>0 .
\end{equation}
For $1\le j\le n$ we have $\beta_{N,j}\ge 2J_{N,j}$, with equality precisely when $n=1$.
\end{lemma}
\begin{proof}
The cofactor relation on the first $n$ columns, together with $r_m(e_N)=\delta_{m0}$, gives
\begin{equation}\label{eq:P}
 P_N(x)=\frac{e_N}{D_0}\sum_{m=0}^n(-1)^m D_m r_m(x).
\end{equation}
Indeed the right side fixes the unit and vanishes on the basis in \eqref{eq:S}. The rows $\tau_m$ are rational. Their normalizations satisfy $\overline{r_m}=(-1)^m r_m$. Conjugate the operator in \eqref{eq:P} before evaluating on $v_j$. The coefficients $D_m$ are real, so subtraction gives \eqref{eq:displ}. Every summand is positive, and $m=1$ occurs for every $n\ge1$. For $j\le n$, the odd and even sums of $D_mM_{mj}$ agree since $P_N(v_j)=0$. The even sum begins with $D_0J_{N,j}$ and has further terms exactly when $n\ge2$.
\end{proof}

The phases in \eqref{eq:BM} are crucial. Conjugating only the real entries of $M$ would miss the difference of the projections. Also, nonsplitting by itself would leave open whether a given column lies in the kernel of a nonzero functional on $W_{N,\C}$.

\subsection{The action for distinct odd indices}
Let $E$ be as in Theorem~\ref{th:hodge} and put $H=V\oplus E$, with $V=\bigoplus_{N\in\cI}V_N$. Denote by $G_H=\mT(H)$ the rational mixed Mumford--Tate group. In the complex Deligne splitting let
\[
 h(z,w)|_{I^{a,b}}=z^a w^b\operatorname{Id}.
\]
Functoriality and tensor compatibility of the splitting give $h(z,w)\in G_H(\C)$ \cite[\S6.1]{BBKT}. These are the splitting spaces for the given Hodge filtration. The splitting itself need not be real.

Every weight-$w_N$ splitting space in $V_{N,\C}$ has first index at least two by \eqref{eq:S}. Their sum is $\mathcal F_N$. Thus for $g=h(2,2)$ and $u_N=2^{w_N}$ we have
\[
 g|_{V_{N,\C}}=u_N\operatorname{Id}+(1-u_N)P_N.
\]
Since $G_H$ is rational, $\bar g\in G_H(\C)$. Using $\overline{P_N}P_N=P_N$ we get
\begin{equation}\label{eq:conjugateg}
 (\bar g^{-1}g)|_{V_{N,\C}}
   =\operatorname{Id}+(u_N-1)\Delta_N .
\end{equation}
On every pure summand of $E$, the operator $g$ is a real scalar. In particular $\bar g^{-1}g$ fixes $E$ pointwise.

View $\cU_\C$ from Theorem~\ref{th:hodge} as a subgroup of $\GL(H_\C)$ by sending $(b_N)_N$ to the operator with blocks $1+b_N\rho_N$ and identity on $E_\C$. Products of any two increments are zero. In additive coordinates
\[
 G_H(\C)\cap\cU(\C)
\]
is a complex vector subspace. In fact, an algebraic subgroup of a vector group in characteristic zero contains the integer multiples of each of its elements and hence, by Zariski closure, its entire complex line.

\begin{proposition}\label{prop:primary}
There are independent parameters $t_N\in\C$ in $G_H(\C)\cap\cU(\C)$ acting on each $V_{N,\C}$ by $1+t_N\Delta_N$. For any selection of one column $j_N\ge1$ per $N$, their joint orbit in the marked entries is all of $\C^{|\cI|}$. This orbit fixes the comparison entries of $E$ whenever a comparison for $E$ is given.
\end{proposition}
\begin{proof}
For $0\le k<|\cI|$ conjugate the element of \eqref{eq:conjugateg} by $h(2^k,2^k)$. As $\Delta_N$ maps the quotient of weight $w_N$ to the unit, the resulting increments are
\[
 \big((2^{-w_N})^k(2^{w_N}-1)\Delta_N\big)_{N\in\cI}.
\]
The nodes $2^{-w_N}$ are distinct. Inverting the Vandermonde matrix in the vector subspace just described isolates each increment on its own block. The value of the marked row becomes
\[
 \sigma_N(1+t_N\Delta_N)v_{j_N}
    =J_{N,j_N}+t_N\beta_{N,j_N}.
\]
Every slope is nonzero by Lemma~\ref{lem:displace}. All operators are the identity on $E_\C$.
\end{proof}

Taking $j_N=1$ for each $N$ gives the orbit calculation needed for Theorem~\ref{th:main}. In particular, we do not need to determine the Mumford--Tate groups of the individual $W_N$.

\section{The full unipotent radical}\label{sec:radical}
The preceding argument uses the fact that the weights $N+1$ are distinct. For a fixed $N$, however, conjugation by $h(z,z)$ acts by the same character on all of $\Hom(W_N,\Q e_N)$. In order to treat several moments at a time we allow the two arguments of $h$ to vary independently.

\subsection{Hodge types and conjugate flags}
Write $w=w_N$ and $q_j=2j$, so $p_j=w-q_j$ for $1\le j\le n$. Arrange the first Hodge indices of $W_N$ in decreasing order, with repetitions, as $p'_1,\ldots,p'_n$. Propositions~\ref{prop:poles} and~\ref{prop:tp} imply $p'_j\ge p_j$. Hodge symmetry and purity give
\[
 \sum_j p'_j=nw/2=n(n+1)=\sum_j p_j .
\]
Hence every inequality is an equality. The quotient has one line $L_j=W_N^{p_j,q_j}$ of each indicated type. By strictness, or directly by injectivity in \eqref{eq:S},
\begin{equation}\label{eq:flags}
 F^{p_j} V_{N,\C}=\langle v_1,\ldots,v_j\rangle .
\end{equation}

\begin{lemma}\label{lem:opp}
For $1\le j\le n$ one has
\[
 F^{p_j} V_{N,\C}\cap\overline{F^{q_j}V_{N,\C}}=0 .
\]
The map $W_{N,\C}\to\C e_N$ induced by $\Delta_N$ is nonzero on each $L_j$.
\end{lemma}
\begin{proof}
Let $M_k$ denote the first $k$ columns with all $n+1$ rows, and put $D_*=\diag((-1)^m)_{m=0}^n$. In the common rows $r_m$ the conjugate columns have matrix $D_*M_k$, since $r_m(\bar v_j)=(-1)^m M_{mj}$. As $q_j=p_{n+1-j}$, the matrix to consider is
\[
 [\,M_j\mid D_*M_{n+1-j}\,].
\]
In the Laplace expansion along the first $j$ columns a row set $I\subset\{0,\ldots,n\}$ of size $j$ contributes the product of two positive minors with sign
\[
 (-1)^{\sum_{m\in I}(m+1)+j(j+1)/2+\sum_{m\notin I}m}
   =(-1)^{n(n+1)/2+j(j+3)/2}.
\]
The sign does not depend on $I$. Thus the matrix is invertible, proving the zero intersection by \eqref{eq:flags}.

In the pure quotient the corresponding intersection is $L_j$. A nonzero $x\in L_j$ has unique lifts in $\mathcal F_N$ and $\overline{\mathcal F_N}$, respectively. They lie in the two smaller flags above by strictness and uniqueness. If $y$ is the lift in $\mathcal F_N$, then $y-\overline{P_N}y$ is the other lift. Their difference $\Delta_N(y)$ cannot vanish by the zero intersection.
\end{proof}

\begin{proof}[Proof of Theorem~\ref{th:hodge}]
The conjugation character on the map from $L_j$ to the unit is
\[
 (z,w)\longmapsto z^{-(N+1-2j)}w^{-2j}.
\]
These characters are distinct as $(N,j)$ varies. For example, when $\cI$ is nonempty choose an integer $b>\max\cI$. At $(2,2^b)$ the values are already distinct since $0<p_j<b$. By Lemma~\ref{lem:opp}, the increment in \eqref{eq:conjugateg} has a nonzero component in each of the corresponding lines. Conjugating by successive powers of $h(2,2^b)$ and applying the same Vandermonde argument gives $\cU_\C\subset G_{H,\C}$.

The rational group $G_H$ preserves each direct summand, fixes the unit lines and preserves the weight filtration. The kernel of its action on the associated graded is therefore contained in $\cU$ and equals it by the inclusion just proved. The graded image is reductive by polarizability \cite[\S6.1]{BBKT}. Hence this kernel is the unipotent radical. The basis assertion is Proposition~\ref{prop:tp}.
\end{proof}

\begin{corollary}\label{cor:subsets}
For $N\in\cI$ choose any at most $n=(N-1)/2$ distinct positive indices $j$. The projection of the joint comparison orbit under $\cU(\C)$ to the entries $\sigma_N(v_j)$ is the full affine space of these entries, with the entries on $E$ fixed.
\end{corollary}
\begin{proof}
The projected columns $\rho_N v_j$ in a given block are independent by Proposition~\ref{prop:tp}. The map $b_N$ can therefore be prescribed arbitrarily on them. The marked row takes $e_N$ to one, and different blocks have independent choices of $b_N$.
\end{proof}

\section{Arithmetic comparison and algebraic independence}\label{sec:arith}

We now turn to the algebraic independence of the numbers $C_N$. Suppose, for instance, that a polynomial in $C_3$ and $C_5$ with coefficients in $\Kp$ vanishes. Only finitely many smooth projective varieties are needed to express its coefficients. Proposition~\ref{prop:primary} allows us to vary the two entries independently while fixing the periods of these varieties. To conclude that the polynomial is zero, we need its vanishing to persist under this action. This is where the two arithmetic hypotheses enter the proof.

\subsection{The arithmetic hypotheses}

Let $K\subset\C$ be a number field over which the data are defined, and let $H_B$ be the rational Betti realization of a system $H$. Via Betti--\'etale comparison, $\operatorname{Gal}(\overline K/K)$ acts on $H_B\otimes\Q_2$. We denote the Zariski closure of its image by $G_2(H)$. With respect to a rational Betti basis and an algebraic de Rham basis, let $c_H$ be the comparison matrix from Betti to de Rham cohomology. Thus $\Pi_H=c_H^{-1}$.

We assume the following two statements in the cases indicated.

\smallskip
\noindent\textbf{\orb\ Period orbit.}
For a compatibly presented system at a number field point, $G_2(H)^\circ$ is the scalar extension of a rational group $G\subset\GL(H_B)$ in the given Betti basis. For a polynomial $F$ over $\Q$ in the matrix entries,
\begin{equation}\label{eq:orbit}
 F(\Pi_H)=0\quad\Longrightarrow\quad
 F(g\Pi_H)=0\quad\text{for every }g\in G(\C).
\end{equation}
This is the part of \cite[Theorem 7.3]{OAIorbit} that we require.

\smallskip
\noindent\textbf{\mtwo\ Arithmetic comparison.}
For a path-geometric system in the sense of \cite[Definitions 6.4--6.7]{OAImt} over a point, with geometric and arithmetic level as there,
\begin{equation}\label{eq:dyadic}
 G_2(H)=\mT(H)_{\Q_2}
\end{equation}
in the Betti marking. This is the point case of \cite[Theorem 15.3]{OAImt}. The generic Mumford--Tate group over a point is the group of its fiber.

\smallskip
On a point, the compatible presentation of \cite[\S8.1]{OAIorbit} allows smooth quasi-projective cohomology, Tate objects, and subquotients of sums of tensor products with corresponding maps in the rational Hodge, algebraic de Rham and arithmetic dyadic realizations. For \mtwo\ we will use the unit coefficient on a point as anchor. Its allowed generators are $H^a(L)(b)$ with $L$ smooth affine of dimension $a$ admitting a smooth projective compactification with simple normal crossings boundary, and $b\in\Z$. Presentations have to agree in all three realizations. We next exhibit them for the joint systems needed here.

\subsection{Reduction to ordinary cohomology}
The boundary $B_U$ in \eqref{eq:V} is a union of smooth divisors with normal crossings. To apply the construction of \cite[(6.3), pp.~24--25]{OAImt}, we group the components of $B_U$ by the cardinality $i$ of the indexing subset, $1\le i\le d$. Components within each group are disjoint since meeting subsets form a chain. This gives smooth transverse divisors $B_i$, possibly disconnected, each preserved by $S_N$.

Let $s_i$ be the canonical section of $\cO_U(B_i)$. In the direct sum of bundles $\bigoplus_i(\cO_U\oplus\cO_U(B_i))$ take the total variety
\[
 Y=\{u_i v_i=s_i,\ 1\le i\le d\},\qquad f:Y\longrightarrow U .
\]
The total variety is smooth of dimension $2d$. At each vanishing pair $(u_i,v_i)=(0,0)$ the base derivatives of the corresponding $s_i$ are independent by transversality. Every other equation has a nonzero derivative in its own fiber variables. The projection $f$ can have singular fibers.

Put $Y_B=f^{-1}B_U$ and let $Y^o$ be the open subset on which all $u_i$ are invertible, with $Y_B^o=Y^o\cap Y_B$. Reset factor $i$ to $(1,s_i)$ by an endomorphism $R_i$ over $U$. These maps commute and preserve the relevant pairs and opens. Their pullbacks define the projector $P_*=\prod_i(1-R_i^*)$, commuting with the $S_N$-action.

\begin{lemma}\label{lem:susp}
The natural maps and the K\"unneth isomorphism give
\begin{equation}\label{eq:susp}
\begin{aligned}
 P_*H^{2d}(Y)&\ \longleftarrow\ P_*H^{2d}(Y,Y_B)
   \ \longrightarrow\ P_*H^{2d}(Y^o,Y_B^o)\\
 &\hspace{35mm}\simeq H^d(U,B_U)(-d),
\end{aligned}
\end{equation}
where both arrows are isomorphisms compatible with all three realizations.
\end{lemma}
\begin{proof}
Check the maps on derived direct images over $U$ in the classical topology. Off $B_U$ both comparisons are immediate. Near a point of $B_U$, trivialize the bundles on a small coordinate polydisk. For the branches through the point the equations are $u_i v_i=z_i$ with distinct coordinates $z_i$. Other factors are products with $\G_m$. Contract the degenerating factors by taking $(u_i,v_i,z_i)$ to $(tu_i,tv_i,t^2z_i)$ for $1\ge t\ge0$. The inverse image of the disk and its boundary part retract onto the same space. Thus the relative direct image has zero boundary stalks. On ordinary cohomology the reset of a degenerating factor acts as the identity, since that factor over its disk is contractible and the reset is the identity on all other factors. The joint projector therefore kills the absolute boundary stalks as well.

On $Y^o=U\times\G_m^d$ the pair is the product pair for $(U,B_U)$ and its relative stalks at the boundary vanish by contracting the base coordinates. This gives the two isomorphisms. In the product, the projector selects $H^1$ in each $\G_m$ factor, giving the last identification. The groups were indexed by sizes, so permutations leave the ordered list of factors unchanged.

All comparison arrows come from algebraic maps of pairs and exterior products. Relative cohomology here may be computed by the cone of the restriction maps with the usual shift. Functorial comparison, also for the closed subspaces, transports the Betti isomorphisms to the algebraic de Rham and geometric \'etale realizations. The maps respect the arithmetic action and filtrations, and strictness gives filtered inverses.
\end{proof}

\subsection{Affine generators, lattices and the common level}
\begin{proposition}\label{prop:admissible}
For any finite $\cI$ and finite direct sum $E$ of cohomology groups of smooth projective varieties over $\aq$, the system $H=(\bigoplus_{N\in\cI}V_N)\oplus E$ has both required presentations after a finite extension of the field of definition.
\end{proposition}
\begin{proof}
Taking sign and twisting by $(d)$ in Lemma~\ref{lem:susp} realizes $V_N$ as a subobject of $H^{2d}(Y)(d)$, with a smooth quasi-projective source. This suffices for the compatible presentation. We give the additional affine step for \mtwo.

For smooth quasi-projective $Y$ and a specified degree $a$, take an affine-space bundle over $Y$ with smooth affine total space by Jouanolou's construction. Explicitly, homogeneous forms of the same degree cutting out the boundary in a projective closure give an affine map from $Y$ to projective space. Indeed the standard opens pull back to principal affine opens of the closure. Pull back the affine complement of the incidence divisor of points and hyperplanes. Its projection to the space of points is an affine-space bundle. This yields the required replacement and does not change cohomology. Take an additional product with affine space if needed to have dimension at least $a$.

Cut successively by general affine hyperplanes down to dimension $a$. For each cut from dimension $b>a$, restriction in degree $a$ is injective by affine weak Lefschetz \cite[Theorem 1.1.3(ii)]{HL}. All varieties can be taken smooth by Bertini. Compactify the final smooth affine variety $L$ with simple normal crossings boundary by resolution in characteristic zero. The pullbacks are algebraic in all three realizations. In particular for $a=2d$ we have a compatible injection $V_N\hookrightarrow H^{2d}(L)(d)$. The sign subobject was selected before the cuts, so the hyperplanes need no equivariance. The same argument for each projective summand of $E$ supplies the remaining generators.

All choices are over some common number field. At a point the conditions on a variation at infinity and on the connection are vacuous, and the weight gradeds are polarizable. Start with integral Betti cohomology modulo torsion. On each rational subspace use its saturated intersection with the lattice, and on quotients use the induced quotient lattice. These operations commute with completion at two and preserve exactness after reduction modulo powers of two. In particular we use the rational sign space before reduction. The denominator $N!$ in $e_{\sg}$ need not be invertible on a dyadic lattice.

After a finite extension we can stabilize all the lattices, include $\sqrt{-1}$, and trivialize the arithmetic actions modulo four, with a Tate summand adjoined if required. This follows from continuity and compactness for the finite list of representations. These are the level conventions of \cite[p.~134]{OAImt}. Extension by finite degree leaves the connected algebraic monodromy group unchanged because the image changes by finite index. A Tate summand is pure and may be retained in $E$.
\end{proof}

\subsection{Polynomial relations over the field of projective periods}
Use the same Betti marking in \orb\ and \mtwo. By \eqref{eq:dyadic} and connectedness of the mixed Mumford--Tate group, the groups $G_{\Q_2}$ and $\mT(H)_{\Q_2}$ coincide as algebraic subgroups of the same general linear group. Faithful flatness gives $G=\mT(H)$ over $\Q$. This comparison uses the arithmetic fundamental group. The geometric fundamental group of a point would give no such conclusion.

\begin{lemma}\label{lem:coeff}
Assume \orb\ and \mtwo. Suppose that for every finite pure projective summand $E$ the joint Mumford--Tate orbit has a subset fixing the entries on $E$ and projecting surjectively onto a specified list of $s$ marked Ising entries. Then these entries are algebraically independent over $\Kp$.
\end{lemma}
\begin{proof}
Suppose that a nonzero polynomial with coefficients in $\Kp$ vanishes on the list. Each coefficient is a rational function in finitely many projective periods with coefficients in $\aq$. Include the corresponding projective cohomology groups in $E$. The finitely many algebraic numbers needed as scalars can themselves be included as periods of $H^0(\operatorname{Spec} L)$ for a number field $L$. Indeed the comparison sends an element of $L$ to its values at all embeddings. Use this finite \'etale scheme over $\Q$ and base change it to the common field of definition.

Choose rational de Rham bases of the original pairs, and include the projective entries in the chosen algebraic frames. Clear denominators that are nonzero at the specified period values. This gives a polynomial over $\Q$ in the marked variables and the additional matrix entries, whose specialization in the marked variables is still nonzero. By \eqref{eq:scale} the marked variables are rational linear functions of the comparison matrix entries. Apply \eqref{eq:orbit} to the resulting polynomial in that matrix. On the specified subset the additional entries remain fixed, while the marked variables range over $\C^s$. This contradicts nonvanishing of the specialized polynomial.
\end{proof}

\begin{proof}[Proof of Theorem~\ref{th:main}]
Let $\cI$ be as in the statement of the theorem. By \eqref{eq:scale} we have $C_N=2J_{N,1}/N!$. Taking $j_N=1$ for every $N\in\cI$ in Proposition~\ref{prop:primary}, we see that the entries $C_N$ vary independently over $\C$ while the periods of any fixed finite sum $E$ of smooth projective cohomology groups remain unchanged. Proposition~\ref{prop:admissible} allows us to apply Lemma~\ref{lem:coeff} to this direct sum. Hence the $C_N$ for $N\in\cI$ are algebraically independent over $\Kp$.
\end{proof}

\begin{remark}
The proof uses the propagation of polynomial relations in \eqref{eq:orbit}. A lower bound for the transcendence degree of the entire comparison matrix alone would not identify the independent entries. No complex translation in the argument is asserted to be the image of an individual Galois element.
\end{remark}

\section{Relations among the odd moments}\label{sec:relations}

We return to the question raised in the introduction. We first show how to recover the constant term in \eqref{eq:alt} directly from the period matrix. This part of the argument is independent of \orb\ and \mtwo.

\subsection{The coefficients of the inhomogeneous relations}
Let $J=(j_0,\ldots,j_n)$ be strictly increasing and define the positive matrix
\[
 A_J=\big(\kappa_{N,j_s} M_{m,j_s}\big)_{0\le m,s\le n}.
\]
Let $A_J^{(0,s)}$ be the square matrix obtained by deleting row $0$ and column $s$.

\begin{proposition}\label{prop:affine}
The coefficients
\begin{equation}\label{eq:coeff}
 a_s=\frac{\det A_J^{(0,s)}}{\det A_J}
\end{equation}
are positive rational numbers and satisfy \eqref{eq:alt}. The corresponding relation of de Rham classes is
\[
 e_N=\sum_{s=0}^n (-1)^s a_s\kappa_{N,j_s}[\omega_{j_s}].
\]
\end{proposition}
\begin{proof}
By Proposition~\ref{prop:tp} the columns give a basis after extension of scalars to $\C$. Since $\kappa_{N,j}[\omega_j]$ is rational over $\Q$, the indicated classes already form a rational basis of $V_{N,\dr}$. The unit of \eqref{eq:ses} is rational in this realization, with comparison $e_N$. Its coordinates are therefore rational. In the rows $r_m$ the right-hand side of the coordinate system is $(1,0,\ldots,0)^t$, so Cramer's rule gives the signed ratios in \eqref{eq:coeff}. Strict total positivity gives the asserted signs. Pairing with $\sigma_N$ gives \eqref{eq:alt}.
\end{proof}

\begin{proof}[Proof of Theorem~\ref{th:all}]
For each $N$, retain $\min\{|\cJ_N|,n\}$ columns, chosen arbitrarily. By Corollary~\ref{cor:subsets}, Proposition~\ref{prop:admissible} and Lemma~\ref{lem:coeff}, the retained entries over all blocks are algebraically independent over $\Kp$. Every remaining entry is a rational affine function of the retained entries of its own block by Proposition~\ref{prop:affine}. In the polynomial ring over $\Kp$, use these equations to substitute for the remaining variables. The resulting quotient is a polynomial ring in the retained variables. Evaluation on those variables is injective by independence, so the substitution equations generate the full kernel. This proves both \eqref{eq:td} and the description of the ideal. The same proof works over every intermediate field $\Q\subseteq K\subseteq\Kp$.
\end{proof}

\begin{corollary}\label{cor:span}
Under \orb\ and \mtwo, the dimension over $\Kp$ of the linear span of all the selected $c_{N,j}$ is
\[
 \sum_{N\in\cI}\min\{|\cJ_N|,n_N\}
   + \one_{\{\exists N\in\cI:\ |\cJ_N|>n_N\}},
 \qquad n_N=(N-1)/2 .
\]
The same dimension holds over $\Q$. In particular any $n+1$ distinct odd moments at a fixed $N=2n+1$ are linearly independent, though they are algebraically dependent.
\end{corollary}
\begin{proof}
The retained entries together with $1$ are linearly independent. The span contains $1$ as soon as one block has more than $n_N$ columns, by \eqref{eq:alt}. The affine expressions from the proof above then give equality.
\end{proof}

\subsection{An exact computation of the relations}
Although \eqref{eq:coeff} expresses each $a_s$ as a quotient of determinants of Bessel moments, it is possible to compute these rational numbers without evaluating any integrals. We use the symmetric power construction underlying the recurrence of Borwein and Salvy \cite{BS}. The contribution at $s=0$ in the Mellin transform gives the constant term in the inhomogeneous sum rule of Zhou \cite[Theorem 2.1]{Zlin}.

Put $\theta=t\,\dd/\dd t$ and form differential operators by left composition
\begin{equation}\label{eq:recop}
 L_0=1,\qquad L_1=\theta,\qquad
 L_{a+1}=\theta L_a-a(N-a+1)t^2L_{a-1}\quad(1\le a\le N).
\end{equation}
Write $L_{N+1}=\sum_{\ell=0}^{n+1} t^{2\ell}Q_\ell(\theta)$ with the powers of $t$ on the left. The rule $\theta t^{2\ell}=t^{2\ell}(\theta+2\ell)$ computes the integer polynomials $Q_\ell$. In particular
\[
 Q_0(X)=X^{N+1},\qquad
 Q_{n+1}(X)=(-1)^{n+1}(N!!)^2 ,
\]
where $N!!=N(N-2)\cdots1$. The last term comes from successively taking the second term in \eqref{eq:recop} for $a=N,N-2,\ldots,1$.

\begin{proposition}\label{prop:rec}
The moments in \eqref{eq:BM} satisfy
\begin{align}
 N!\,\delta_{m0}+\sum_{\ell=1}^{n+1} Q_\ell(-2\ell) B_{N,m,\ell}&=0,\label{eq:initial}\\
 \sum_{\ell=0}^{n+1} Q_\ell(-2k-2\ell) B_{N,m,k+\ell}&=0\qquad(k\ge1).\label{eq:next}
\end{align}
\end{proposition}
\begin{proof}
Let $f$ be the product of $m$ factors $I_0$ and $N-m$ factors $K_0$. Each factor $y$ satisfies $\theta^2 y=t^2y$. By the product rule $L_a f$ is $a!$ times the sum over $a$-element subsets of factors of the product obtained by applying $\theta$ to the selected factors once. Indeed, differentiating an already selected factor gives the term $a(N-a+1)t^2 L_{a-1}f$ in $\theta L_af$, which is subtracted in \eqref{eq:recop}. Hence $L_{N+1}f=0$.

For $\Rea s>0$ let $F_m(s)=\int_0^\infty t^{s-1}f(t)\,\dd t$. At infinity the exponential decay rate is $N-2m>0$, and at zero the growth is logarithmic to a finite power. The same bounds up to polynomial factors at infinity and powers of logarithms at zero hold for $\theta$-derivatives \cite[\S\S10.25, 10.30--31, 10.40]{DLMF}. Integrating by parts yields
\[
 \sum_{\ell=0}^{n+1}Q_\ell(-s-2\ell)\,F_m(s+2\ell)=0 .
\]
Setting $s=2k$ proves \eqref{eq:next}. At zero $K_0(t)=\log(1/t)+O(1)$ and $I_0(t)=1+O(t^2)$. Thus as $s\downarrow0$,
\[
 F_m(s)=\frac{(N-m)!}{s^{N-m+1}}+O(s^{-(N-m)}),
\]
by integrating powers of $\log(1/t)$ on $(0,1)$. Since $N+1$ is even, $Q_0(-s)F_m(s)\to N!\,\delta_{m0}$. This gives \eqref{eq:initial}.
\end{proof}

Equations \eqref{eq:initial} and \eqref{eq:next} express the vacuum moments successively in coordinates relative to $(1,B_{N,0,1},\ldots,B_{N,0,n})$. They also hold as column identities when the constant $1$ is replaced by the column $(1,0,\ldots,0)^t$ and the moments by their columns $(B_{N,m,j})_{m=0}^n$. The latter statement justifies computing the unique coordinates without any assumption on the numerical independence of the first row. To convert the moment columns to the columns of $A_J$, multiply column $j$ by $2^N/(N!(2j-1)!)$ and row $m$ by $2^{-m}$. The unit column is unchanged by the row scaling.

\begin{example}\label{ex:rec}
For $N=5$, the three coefficients $Q_\ell(-2\ell)$ with $1\le\ell\le3$ are $-80,1140,-225$. Thus $16B_{5,0,1}-228B_{5,0,2}+45B_{5,0,3}=24$. Since $C_{5,2j-1}=2^5 B_{5,0,j}/(5!(2j-1)!)$, we obtain
\[
 10C_{5,1}-855C_{5,3}+3375C_{5,5}=4,
\]
as in the introduction. The indices need not be consecutive. For example, taking $j=1,3,4$ gives
\[
 960C_{5,1}-2574450C_{5,5}+6733125C_{5,7}=536 .
\]
At $N=7$ the first four columns give
\[
 28C_{7,1}-19278C_{7,3}+930300C_{7,5}-3472875C_{7,7}=8.
\]
These identities require neither arithmetic hypothesis.
\end{example}

\appendix
\section{Comparison with the Kloosterman motive}\label{app:kl}
In this appendix we identify the pure quotient $W_N$ in \eqref{eq:sesintro} with the middle Kloosterman cohomology of \cite{FSY}. This gives a second interpretation of the Hodge numbers computed in Section~\ref{sec:radical}. The weight-zero class $e_N$ belongs to the relative group $V_N$ and maps to zero under this identification of the quotient.

\subsection{The blow-up of the torus}
Let
\[
 K_N=\big\{y\in\G_m^N:\ \textstyle\sum_i(y_i+y_i^{-1})=0\big\}.
\]
It is smooth for odd $N$, since at a singular point all $y_i$ would equal $\pm1$. Let $\mu_2$ act by simultaneous negation and $S_N$ by permutations. Write $H^{\sg,\mu_2}$ for the sign part of the invariants under $\mu_2$.

\begin{proposition}\label{prop:blow}
There is a decomposition of rational Hodge structures with their indicated weights
\begin{equation}\label{eq:blow}
 H^d(K_N)^{\sg,\mu_2}(-1)\ \simeq\ \Q(-N)\oplus W_N .
\end{equation}
In particular, for the Kloosterman connection of \cite{FSY}, we have an isomorphism of pure Hodge structures
\[
 W_N\simeq H^1_{\mathrm{mid}}(\G_m,\Sym^N\mathrm{Kl}_2).
\]
\end{proposition}
\begin{proof}
Write $y=\lambda x$ with $x_N=1$. The quotient by simultaneous negation is obtained by keeping $s=\lambda^2$, so
\[
 K_N/\mu_2\simeq\{(x,s)\in T\times\G_m:\ s A+A'=0\}.
\]
Complete the scale coordinate to obtain
\[
 \widetilde T=\{(x,[s:t])\in T\times\PP^1:\ sA+tA'=0\}
     \simeq \Bl_{Z^\circ} T .
\]
Indeed $A,A'$ cut out the smooth codimension-two center by a regular sequence. The displayed incidence equation is the graph closure of $[-A':A]$ and gives the blow-up. Under a change of representative $x\mapsto c x$ the ratio $s/t$ changes to $c^{-2}s/t$. With this transformation after renormalizing the permuted coordinates, the identification is $S_N$-equivariant.

The omitted divisors over $[0:1]$ and $[1:0]$ are disjoint copies of $D_-\cap T$ and $D_+\cap T$. They have no sign cohomology by Lemma~\ref{lem:block}. Gysin and transfer for the free action of $\mu_2$ give
\[
 H^d(K_N)^{\sg,\mu_2}\simeq H^d(\widetilde T)^\sg
  \simeq H^d(T)^\sg\oplus H^{d-2}(Z^\circ)^\sg(-1).
\]
The second isomorphism is the blow-up formula. In codimension two its two maps are pullback and pullback from the center followed by the Gysin map from the exceptional divisor. The projective bundle formula on that divisor, together with the comparison of the two complements, gives the decomposition equivariantly. Now $H^d(T)^\sg=\Q(-d)$ and Lemma~\ref{lem:Z} applies to the other summand. Twisting by $(-1)$ proves \eqref{eq:blow}.

The first summand of \eqref{eq:blow} has weight $2N>N+1$. The weight $N+1$ graded piece is the middle Kloosterman cohomology by \cite[Theorem 3.8]{FSY}, with their $k=N$ and their $n=1$. The character is sign on $S_N$ and trivial on $\mu_2$. The Hodge numbers in \cite[Theorem 1.8]{FSY} thus agree with the direct calculation.
\end{proof}

The absolute group in \eqref{eq:blow} is split. The unit line of $V_N$ and its displacement cannot be recovered by replacing the relative group with this absolute one.

\begin{corollary}\label{cor:pure}
For $1\le m\le n$ and $j\ge1$ we have $B_{N,m,j}\in\Kp$. Under \orb\ and \mtwo\ the independence assertions for the vacuum moments therefore allow these non-vacuum moments in the coefficient field.
\end{corollary}
\begin{proof}
By Lemma~\ref{lem:rows}, the rational row $\tau_m$ factors through $W_N$ when $m>0$. Its value on $v_j$ is a period of $H^{d-2}(Z)^\sg(-2)$ because the residue projection in \eqref{eq:ses} is compatible with comparison. This lies in $\Kp$ by smooth projectivity and the Tate period. Now apply \eqref{eq:matrix} and use $2\pi i\in\Kp$.
\end{proof}

\subsection{A finite-field identity}
We record an arithmetic check on the quotient that does not use the numerical period statements. Let $q$ be a power of $p>N$, choose $\ell\ne p$, and write $T_N(q)$ for the trace of geometric Frobenius on $H^{d-2}_{\et}(Z_{\overline{\F}_q},\Q_\ell)^\sg$ before twisting. The charts of Lemma~\ref{lem:snc} give a smooth projective model at these primes. The boundary argument in Lemmas~\ref{lem:block} and~\ref{lem:Z} applies to \'etale cohomology, using smooth proper base change for concentration and the projective-space resolution to remove the boundary.

For a nontrivial additive character $\psi$ of $\F_q$ define
\[
 K(u)=\sum_{x\in\F_q^\times}\psi(x+u/x),\qquad
 h_0(X)=1,\quad h_1(X)=X,\quad h_a(X)=Xh_{a-1}(X)-q h_{a-2}(X).
\]

\begin{proposition}\label{prop:finite}
The Frobenius trace on the realization of $W_N$ is
\begin{equation}\label{eq:trace}
 q^2 T_N(q)=\sum_{u\in\F_q^\times} h_N(K(u))-1 .
\end{equation}
\end{proposition}
\begin{proof}
Apply the compactly supported trace formula \cite[Tag 03V2]{Stacks} to the permutation twists of $Z^\circ$ and take the signed average. The surviving degree $d-2$ is even. For a permutation $\pi$ every projective point fixed by $\pi$ composed with $q$-power Frobenius has exactly $q-1$ fixed lifts in $(\overline{\F}_q^\times)^N$. In fact, if the tuple is carried to $\lambda$ times itself, solve $c^{q-1}=\lambda^{-1}$. Tuples with repeated coordinates cancel in the signed sum by a transposition. For a tuple with distinct coordinates the $N!$ orderings yield the same sign, that of Frobenius on the roots of the monic polynomial of the tuple. It follows that $(q-1)T_N(q)$ is the signed count of squarefree monic degree-$N$ polynomials over $\F_q$ with nonzero constant term for which both the sum of the roots and the sum of their inverses vanish.

In the integral group ring of the additive group $\F_q^2$ let $C(t)$ count all monic polynomials with nonzero constant term, marked by degree and by the two sums just given, with multiplicities. Write $[x,y]$ for the group-ring basis and $\delta=[0,0]$. The signed squarefree series equals $1/C(-t)$, since an irreducible factor of degree $b$ contributes sign $(-1)^{b-1}$. If $U_0$ is the sum of all basis vectors and $X_0,Y_0$ the sums over the axes, the coefficients of $C$ satisfy
\[
 C_0=\delta,\quad C_1=\sum_{z\ne0}[z,z^{-1}],\quad
 C_2=U_0-X_0-Y_0+q\delta,\quad C_a=(q-1)q^{a-3} U_0\quad(a\ge3).
\]
For a quadratic $X^2+bX+c$ the sums are $-b$ and $-b/c$. In degree at least three they may be prescribed independently once the constant term is chosen.

At the character $[x,y]\mapsto\psi(ax+by)$ with $ab\ne0$, the series $1/C(-t)$ becomes $(1-K(ab)t+qt^2)^{-1}$. Exactly one zero gives $(1+t)^{-1}$ and the trivial character gives $(1+qt)/(1+t)$. Take the degree-$N$ coefficient and average over all $q^2$ characters to extract the coefficient of $\delta$. For odd $N$ this yields
\[
 (q-1)T_N(q)=q^{-2}\left((q-1)\sum_{u\ne0}h_N(K(u))-2(q-1)+(q-1)\right).
\]
This proves \eqref{eq:trace}, including the factor $q^2$ from the two twists.
\end{proof}

For $q=p$ the formula agrees with \cite[(1.7)]{FSY}, since the trace convention for the Kloosterman sheaf is $-K(u)$ and $N$ is odd. This check concerns only the pure quotient. Frobenius traces are additive in exact sequences and cannot establish the nonsplitting used in Section~\ref{sec:cofactor}.

\clearpage
\section{Computations}\label{app:comp}

The three programs accompanying this paper are included in the directory \texttt{anc}.

\subsection{The inhomogeneous relations}

We use \texttt{moment\_relations.py} to compute the coefficients of \eqref{eq:alt} by rational arithmetic using \eqref{eq:recop}--\eqref{eq:next}. For each $1\leq n\leq 7$, we take $N=2n+1$ and choose $n+1$ distinct indices from $\{1,\ldots,n+5\}$. This gives
\[
 \sum_{n=1}^7\binom{n+5}{n+1}=1281
\]
systems. In each case we obtain the alternating signs in \eqref{eq:alt}.

\subsection{The Bessel moments}

As a check on the normalization in \eqref{eq:matrix}, we use \texttt{period\_checks.py} to compare the Bessel integrals with direct integration over the ordered sectors. We also compare the cofactor ratios in \eqref{eq:coeff} with the coefficients obtained from the recurrence. For each $N=2n+1$ in the table, we take all $(n+1)$-element subsets of $\{1,\ldots,n+2\}$ and report the largest relative discrepancy, using 60 working digits.
\begin{center}
\small
\renewcommand{\arraystretch}{1.12}
\begin{tabular}{@{}rrrr@{}}
\toprule
$N$& $C_N$ (rounded) & Sets tested & Relative discrepancy\\
\midrule
3 &0.781302412896 &3& $8.6\cdot10^{-61}$\\
5 &0.665759800200 &4& $1.1\cdot10^{-60}$\\
7 &0.639973046828 &5& $6.8\cdot10^{-60}$\\
9 &0.633126515859 &6& $8.5\cdot10^{-59}$\\
11&0.631218993607 &7& $2.3\cdot10^{-56}$\\
13&0.630682109474 &8& $4.9\cdot10^{-54}$\\
\bottomrule
\end{tabular}
\end{center}
The last column measures the agreement of the two computations. It gives no bound on the error in an individual integral.

\subsection{The finite-field identity}

For $N=3,5,7$ and $p=11,13,17$, the program \texttt{finite\_checks.py} computes the right-hand side of \eqref{eq:trace} at $q=p$ both in the additive group ring and by cyclotomic summation. It also compares the normalized determinant signs in ranks one through three with \cite[Theorem 1.2.3(1)]{Yun}. None of the proofs in this paper depend on these computations.

\phantomsection
\pdfbookmark[1]{AI Disclosure}{disclosure}
\section*{AI Disclosure}
The author used ChatGPT 6.3 Astra (OpenAI) to assist in developing and testing the mathematical arguments, drafting and revising the proofs and exposition, and writing and running the accompanying programs. The author is responsible for the contents of this paper.

\clearpage
\phantomsection
\pdfbookmark[1]{References}{bibliography}
\end{document}